\documentclass[11pt]{article}
\usepackage[hmargin=1in,vmargin=0.9in]{geometry}
\usepackage{amsmath,amssymb,amsthm,mathtools,booktabs,microtype}
\usepackage[colorlinks=true,linkcolor=blue,urlcolor=blue,citecolor=blue]{hyperref}
\newtheorem{theorem}{Theorem}[section]
\newtheorem{lemma}[theorem]{Lemma}
\newtheorem{corollary}[theorem]{Corollary}

\newtheorem{proposition}[theorem]{Proposition}
\newcommand{\E}{\mathbb E}
\newcommand{\Pp}{\mathbb P}
\newcommand{\R}{\mathbb R}
\newcommand{\Cov}{\operatorname{Cov}}
\newcommand{\tr}{\operatorname{tr}}
\newcommand{\norm}[1]{\left\lVert#1\right\rVert}

\title{Gaussian quadratic calibration for Euclidean MOSUM\\under strong cross-sectional dependence}
\author{Wei Biao Wu}
\date{Dec 1, 2026}
\begin{document}
\maketitle
\begin{abstract}
We study Gaussian calibration of Euclidean moving-sum maxima for mean changes in high-dimensional causal time series. Finite-memory approximation, smooth comparison under local dependence, and an external anti-concentration inequality for Gaussian quadratic maxima yield an explicit distributional bound. The comparator retains the joint quadratic structure of Gaussian window vectors and permits singular covariance matrices. An effective-rank interpretation separates ambient dimension from covariance geometry. A full-rank common-factor model has approximation bounds uniform in ambient dimension, while its standardized Gaussian quadratic marginal has a non-Gaussian limit. We compare the result with existing MOSUM and convex-set approximation theory and exhibit an obstruction to one direct sparsely convex-set specialization. We also prove covariance-perturbation and residual-contamination bounds, a sharper Gaussian critical-value envelope, and simultaneous but conservative change-location confidence sets. Residual calibration under alternatives is conditional on an explicit preliminary mean-estimation guarantee. Oracle experiments examine both conventional designs and strong-factor models, comparing quadratic calibration with a matched scalar Gaussian surrogate. Short-window approximation, efficient local uncertainty, and a complete feasible segmentation procedure remain unresolved. The results establish sufficient conditions, not optimality or a general superiority claim.
\end{abstract}

\section{Introduction}
Many multivariate time series exhibit changes in a mean vector whose coordinates may move together. Euclidean aggregation is natural for such alternatives because it combines evidence across coordinates. Moving sums provide a local contrast, while maximization over time accommodates unknown change locations. The statistical difficulty is that adjacent contrasts share most of their observations, the underlying observations may themselves be dependent, and a Euclidean norm is a nonlinear functional of a high-dimensional vector.

This paper develops an explicit Gaussian approximation for the maximum of Euclidean MOSUM contrasts under the causal dependence framework of Wu~\cite{wu2005}. The approximation Gaussianizes the window vectors through temporal averaging and retains their joint quadratic distributions after squaring. This can be useful when a few common factors dominate the covariance and cross-sectional averaging does not yield an approximately Gaussian squared norm. Theorem~\ref{thm:factor-example} gives a full-rank example with a non-Gaussian limiting quadratic marginal and an oracle approximation bound uniform in the ambient dimension.

The contribution is the particular approximation bound and its scale-dependent domain of validity. Exact covariance matching, Euclidean MOSUM, Gaussian resampling, and functional dependence are established ingredients. We make the comparison with existing convex-set approximation theory explicit in Section~\ref{sec:comparison}, and interpret the dimensional conditions through effective rank in Section~\ref{sec:effective-rank}. The anti-concentration theorem in the supplied manuscript of Shevtsov~\cite{shevtsov} is an external mathematical input; it is not proved here. The main Gaussian approximation and the inferential statements that depend on it are conditional on the validity of that input in the stated form.

The statistical consequences include an oracle global test, a conditional Gaussian calibration theorem using an estimated covariance, and simultaneous noise-envelope statements for separated changes. A deterministic residual-contamination bound quantifies the cost of estimating a changing mean before covariance estimation. This makes the missing preliminary-estimation requirement explicit, without claiming that it has been established for a fully specified segmentation algorithm. The global confidence sets remain conservative; the numerical results and discussion distinguish distributional calibration from useful localization uncertainty.

\subsection{Related literature and positioning}
\paragraph{Panel and high-dimensional change points.}
Different aggregation schemes address different patterns of change. Horv\'{a}th and Hu\v{s}kov\'{a}~\cite{HorvathHuskova2012} develop panel mean-change tests, Jirak~\cite{jirak2015} studies uniform coordinatewise tests, and Cho~\cite{Cho2016} combines ordered coordinatewise CUSUM statistics through a double CUSUM construction. Sparse alternatives and sparse projections are treated by Enikeeva and Harchaoui~\cite{eh2019} and Wang and Samworth~\cite{ws2018}. These methods provide relevant alternatives when a mean shift affects only a small subset of coordinates. Cho and Fryzlewicz~\cite{ChoFryzlewicz2015} develop sparsified binary segmentation for changes in the second-order structure of high-dimensional time series, a different inferential target from the mean changes considered here. Graph-based scans offer another approach to multivariate distributional changes~\cite{ChenZhang2015}.

Li, Chen, Wang and Wu~\cite{lcww2024} are especially close to the present problem because they study Euclidean and two-way MOSUM statistics. Their cited preprint's Theorem 1 approximates centered squared MOSUM statistics by Gaussian scalar variables. Our comparator instead retains the joint distribution of Euclidean norms of Gaussian window vectors, or equivalently their quadratic forms after squaring. Self-normalized approaches include Wang and Shao~\cite{wsh2020} for high-dimensional time-series means and Wang et al.~\cite{wzvs2022} for change-point inference. Wang and Shao~\cite{dating2023} study estimation of the break location. These papers motivate the distinction between global testing, break dating, and distributional calibration; our results do not claim to improve their detection or localization rates.

\paragraph{Local contrasts, multiscale procedures, and uncertainty.}
The screening and ranking algorithm of Niu and Zhang~\cite{NiuZhang2012} uses differences between adjacent local averages and local maxima to identify candidate changes. Its underlying sequence is univariate, so its use of a high-dimensional mean vector should be distinguished from a growing observation dimension $p$. Eichinger and Kirch~\cite{ek2018} establish multiple-change estimation theory for MOSUM procedures, and Cho and Kirch~\cite{ck2022} develop bootstrap confidence intervals for the resulting change estimators. Wild binary segmentation~\cite{Fryzlewicz2014} uses random intervals to separate changes, while the multiscale approach of Frick, Munk and Sieling~\cite{FrickMunkSieling2014} combines change detection with confidence inference. Detection and localization theory for independent univariate observations is developed by Wang, Yu and Rinaldo~\cite{WangYuRinaldo2020} and Verzelen et al.~\cite{VerzelenEtAl2023}. These results are useful benchmarks, but their assumptions and calibration targets differ from our simultaneous Euclidean noise envelope under causal dependence.

\paragraph{Functional dependence and strong approximation.}
The causal representation used here belongs to a broader program of limit theory for nonlinear time series. Wu and Shao~\cite{WuShao2004} study iterated random functions, and Wu~\cite{wu2005,Wu2007} develops functional dependence measures and strong invariance principles. Berkes, Liu and Wu~\cite{BerkesLiuWu2014} obtain Koml\'{o}s--Major--Tusn\'{a}dy approximation under dependence; Karmakar and Wu~\cite{KarmakarWu2020} study strong Gaussian approximation for vector-valued time series. Probability and moment inequalities expressed through dependence measures are developed by Liu, Xiao and Wu~\cite{LiuXiaoWu2013}, while Wu and Wu~\cite{WuWu2016} give performance bounds for high-dimensional linear models with correlated errors. Zhang and Wu~\cite{zw2017} directly address Gaussian approximation for coordinate maxima of sums in high-dimensional time series. These works supply the probabilistic context for finite-memory approximation and dependence-adjusted bounds. A growing-dimensional maximum of Euclidean window norms requires additional control of the nonlinear functional; it is not obtained merely by citing a partial-sum invariance principle.

\paragraph{Gaussian comparison and anti-concentration.}
Chernozhukov, Chetverikov and Kato develop Gaussian approximation and multiplier bootstrap for maxima of high-dimensional sums~\cite{CCK2013}, Gaussian comparison and anti-concentration inequalities~\cite{CCK2015}, and central limit and bootstrap theorems over high-dimensional classes of sets~\cite{CCK2017}. Their work on honest adaptive confidence bands~\cite{CCK2014} illustrates the role of anti-concentration in turning distributional approximation into uniform inference. These results motivate our separation of smooth comparison, anti-concentration, and quantile calibration, although they do not directly establish the dependent Euclidean MOSUM bound proved below.

For nonlinear Gaussian functionals, Carbery and Wright~\cite{CarberyWright2001} give polynomial small-ball inequalities, while Bogachev, Kosov and Popova~\cite{BogachevKosovPopova2021} study densities of homogeneous and convex Gaussian functionals, with applications to maxima of quadratic forms. A maximum of quadratic polynomials need not itself be a polynomial, and density results must be used with their stated nondegeneracy assumptions. Accordingly, the specific quadratic-maxima inequality used in our proof remains the supplied theorem of Shevtsov~\cite{shevtsov}; the additional references explain its mathematical setting rather than replace that input.

\paragraph{Estimating the covariance for calibration.}
Wu and Pourahmadi~\cite{WuPourahmadi2009} analyze banded sample autocovariance matrices, and Xiao and Wu~\cite{XiaoWu2012} establish covariance-estimation theory for stationary time series. This literature motivates regularizing temporal covariance before Gaussian simulation. Our feasible procedure uses a positive semidefinite block Toeplitz estimate with Bartlett tapering and an explicitly proved operator-norm bound. It targets the finite-sample covariance of the entire observed vector; replacing it by a long-run covariance would require a separate approximation argument. Taken together, the preceding literature motivates a sufficient-condition analysis of Gaussian quadratic calibration under explicit moment, dependence, and covariance-geometry assumptions.

\subsection{Comparison with Gaussian approximation over convex sets}\label{sec:comparison}
The precise contribution concerns the geometry and assumptions of the approximation, not covariance matching alone. Chang, Chen and Wu~\cite{ChangChenWu2024} already use the exact covariance of a normalized sum and treat dependent approximation over several convex-set classes. Fang and Koike~\cite{FangKoike2024} study independent sums over balls and convex sets. Liu, Yang and Zhou~\cite{LiuYangZhou2025} develop convex and Wasserstein approximation for nonstationary time series. Their results require separate specialization to overlapping MOSUM windows.

With the notation of Section~2, write $S_i^X=\sum_{t=1}^n a_{it}X_t$ and define
\[
 U_t=(\sqrt n\,a_{it}X_t)_{i\in I}\in\R^{Np},\qquad
 n^{-1/2}\sum_{t=1}^nU_t=(S_i^X)_{i\in I}.
\]
For $z\ge0$, the set
\[
 A_z=\{x\in(\R^p)^N:\norm{x_i}_2\le z\text{ for every }i\in I\}
\]
is an intersection of convex sets, each involving $p$ coordinates. Thus it is $p$-sparsely convex in the terminology of Chang, Chen and Wu~\cite{ChangChenWu2024}. Their Theorem~9 invokes Condition~6, a uniform variance lower bound for all unit directions with at most $p$ nonzero entries.

There is a concrete obstruction to applying that condition to the displayed embedding. Suppose $X_t$ are iid with covariance $I_p$, $p\ge2$, and $N\ge2$. For adjacent admissible windows,
\[
 S_{i+1,j}^X-S_{i,j}^X
 =\frac{X_{i+m+1,j}-2X_{i+1,j}+X_{i-m+1,j}}{\sqrt{2m}}.
\]
The three time indices are distinct, so this difference has variance $3/m$. Consequently the two-sparse unit direction corresponding to $(S_{i+1,j}^X-S_{i,j}^X)/\sqrt2$ has variance $3/(2m)$, which vanishes as $m\to\infty$. The uniform lower bound therefore fails even though every individual window has covariance $I_p$. This calculation obstructs that particular direct application; it does not exclude a different embedding or a more targeted convex-set theorem. Our bound instead uses the quadratic scale $\nu_m$ and records deterioration through $\chi$.

\begin{table}[htbp]
\centering\small
\caption{Scope of the closest approximation comparisons. Entries summarize selected results, not every theorem in each work.}
\label{tab:comparison}
\begin{tabular}{@{}p{0.21\linewidth}p{0.35\linewidth}p{0.35\linewidth}@{}}
\toprule
{\raggedright Work\par} & {\raggedright Approximation and assumptions\par} & {\raggedright Relevance and distinction\par}\\
\midrule
{\raggedright Li et al.~\cite{lcww2024}\par} & {\raggedright Gaussian scalar array for centered squared MOSUM; cross-sectional averaging. The cited preprint's Theorem~1 assumes $q\ge8$ and spatial independence.\par} & {\raggedright Later extensions allow weak spatial dependence. The comparator and source of averaging differ from ours.\par}\\[3pt]
{\raggedright Chang et al.~\cite{ChangChenWu2024}\par} & {\raggedright Dependent sums over convex-set classes; exact covariance and parametric bootstrap.\par} & {\raggedright The sparsely convex-set result has a nondegeneracy condition obstructed by the adjacent-window calculation above.\par}\\[3pt]
{\raggedright Fang and Koike~\cite{FangKoike2024}\par} & {\raggedright Fourth-moment bounds for independent sums over convex sets and Euclidean balls.\par} & {\raggedright A single-ball result is not automatically a bound for many overlapping-window balls.\par}\\[3pt]
{\raggedright Liu et al.~\cite{LiuYangZhou2025}\par} & {\raggedright Convex and Wasserstein approximation for nonstationary time series, with multiplier bootstrap.\par} & {\raggedright Rates depend on dimension, tails and dependence; applicability to the stacked windows needs separate verification.\par}\\[3pt]
{\raggedright This paper\par} & {\raggedright Maximum of Gaussian vector norms under finite vector moments $q\ge3$; positive quadratic variance, allowing singular covariance.\par} & {\raggedright Temporal averaging; explicit but conservative scale-dependent rates. Useful feasible localization remains a separate issue.\par}\\
\bottomrule
\end{tabular}
\end{table}

The comparison with Li et al.~\cite{lcww2024} is complementary: preserving Gaussian quadratic structure is useful when cross-sectional averaging does not make that structure approximately normal. It does not establish sharper rates in their weak-spatial-dependence regime. The effective-rank and factor calculations below identify concrete settings in which the distinction matters. Broad priority claims, optimality claims, and claims that existing convex-set results cannot be adapted are not made.

\section{Model, statistic, and inferential targets}
We observe $Y_t\in\R^p$, $1\le t\le n$, with
\begin{equation}\label{eq:model}
 Y_t=\mu_t+X_t,\qquad
 \mu_t=\mu_0+\sum_{k=1}^J d_k\boldsymbol1\{t>\tau_k\},
 \qquad d_k\ne0.
\end{equation}
The change locations satisfy $1\le\tau_1<\cdots<\tau_J<n$. The noise is a stationary mean-zero causal process
$X_t=g(\varepsilon_t,\varepsilon_{t-1},\ldots)$ driven by iid innovations. Both $p$ and the parameters of the process may depend on $n$. All uniform asymptotic statements refer to the displayed bounds on these arrays.

For an integer window length $m$ with $n\ge2m+1$, let
\[
 I=\{m+1,\ldots,n-m\},\qquad N=n-2m,
 \qquad S_i^U=\frac1{\sqrt{2m}}
 \left(\sum_{t=i+1}^{i+m}U_t-\sum_{t=i-m+1}^{i}U_t\right).
\]
Define $F_i=\norm{S_i^Y}_2$ and $T_Y=\max_{i\in I}F_i$; define $T_X$ analogously. The null hypothesis is $H_0:J=0$. Under $H_0$, the constant mean cancels and $T_Y=T_X$ exactly. Alternatives concern changes in the mean only; the noise covariance structure remains stationary.

Let $(Z_t)$ be a centered stationary Gaussian process with
$\Cov(Z_s,Z_t)=\Cov(X_s,X_t)$ for all $s,t$, and put $T_Z=\max_{i\in I}\norm{S_i^Z}_2$.
The covariance kernel of $X$ is positive semidefinite, so this Gaussian process exists. The approximation error of interest is
\begin{equation}\label{eq:rho}
 \rho_{n,m}=\sup_z|\Pp(T_X\le z)-\Pp(T_Z\le z)|.
\end{equation}
This also controls the unnormalized statistic $\sqrt{2m}\,T_Y$ and upper-tail probabilities. No inverse covariance matrix or spatial independence is assumed.

\paragraph{Necessary scope restrictions.}
Causality and mean zero alone cannot guarantee Gaussian calibration. For iid scalar Rademacher observations and $m=1$, the unnormalized maximum is at most two, whereas the matching Gaussian maximum diverges in probability. The assumptions below control moments, temporal dependence, quadratic variance, and the growth of the window length.
\section{Assumptions and the main bound}
For a vector random variable write $\norm{U}_{q,2}=(\E\norm{U}_2^q)^{1/q}$. Replace $\varepsilon_0$ by an independent copy and write $X_k^{\{0\}}$ for the resulting version of $X_k$. For fixed $q\ge3$ define
\[
 \delta_q(k)=\norm{X_k-X_k^{\{0\}}}_{q,2},\quad
 \Theta_q(\ell)=\sum_{k=\ell}^{\infty}\delta_q(k),\quad
 D=\sum_{k=0}^{\infty}\delta_2(k),\quad K=\norm{X_0}_{3,2}.
\]
Assume $\norm{X_0}_{q,2}<\infty$ and $\sum_{k\ge0}\delta_q(k)<\infty$. These are vector Euclidean dependence measures; their dependence on $p$ is retained explicitly.

By stationarity the matrix $V_m=\Cov(S_i^X)=\Cov(S_i^Z)$ is independent of $i$. Set
\begin{equation}\label{eq:nu}
 \nu_m=\sqrt{2\tr(V_m^2)}>0,\qquad
 \chi=\frac{D^2}{\nu_m},\qquad \kappa=\frac{K}{D}.
\end{equation}
Here $\nu_m$ is the standard deviation of $\norm{S_i^Z}_2^2$, not of $\norm{S_i^Z}_2$. Positive $\nu_m$ allows $V_m$ to be singular. It also implies $D>0$.

\begin{theorem}[Finite-sample Gaussian approximation]\label{thm:main}
Under the preceding assumptions and the quadratic anti-concentration input stated in \eqref{eq:AC-square}, there is a constant $C_q$, depending only on $q$, such that for every integer $\ell\ge1$ and every $0<r<1/2$, with $\Lambda=\log(2N/r)$,
\begin{align}\label{eq:main}
 \rho_{n,m}\le \min\left\{1, C_q\left[r
 +\left\{\frac{n\ell^2\kappa^3\chi^3\Lambda^{13/2}}{m^{3/2}}\right\}^{1/7}
 +\left\{\chi\sqrt m\,\frac{\Theta_q(\ell)}D
       \left(\frac Nr\right)^{1/q}\Lambda^{3/2}\right\}^{1/2}
 \right]\right\}.
\end{align}
There is no cross-sectional independence assumption. The covariance of the comparator is the exact finite-sample covariance of the full collection of windows.
\end{theorem}

The first term in braces is the finite-memory smooth-comparison error after optimizing the smoothing width. The second is the memory-truncation error. One may minimize the right side over $\ell$ and $r$. The dependence on $p$ enters through $K,D,\nu_m$, and $\Theta_q$, rather than through an unreported dimension-dependent constant.

\section{Explicit rates and dimensional regimes}
\begin{corollary}[Finite memory and geometric decay]\label{cor:geo}
Suppose $\kappa\le C$ and $\chi\le C\sqrt p$ uniformly.
If $X_t$ depends only on $\varepsilon_t,\ldots,\varepsilon_{t-\ell_0+1}$, then
\begin{equation}\label{eq:finite}
 \rho_{n,m}\le C_q\left[n^{-1}+
 \left\{\frac{n\ell_0^2p^{3/2}(\log(2n))^{13/2}}{m^{3/2}}\right\}^{1/7}\right]\wedge1.
\end{equation}
If instead $\Theta_q(\ell)/D\le C e^{-c\ell}$, $p$ grows at most polynomially in $n$, and $m\le n/2$, then choosing $\ell=\lceil C_0\log(2n)\rceil$ with sufficiently large fixed $C_0$ gives
\begin{equation}\label{eq:geo}
 \rho_{n,m}\le C_q\left[n^{-1}+
 \left\{\frac{np^{3/2}(\log(2n))^{17/2}}{m^{3/2}}\right\}^{1/7}\right]\wedge1.
\end{equation}
Constants may also depend on the uniform assumption constants and the polynomial growth exponent.
\end{corollary}
\begin{proof}
Take $r=n^{-1}$ for $n>2$. In the finite-memory case use $\ell=\ell_0$, so $\Theta_q(\ell)=0$. In the geometric case choose $C_0$ large enough that the last term of \eqref{eq:main} is at most $n^{-1}$. The factor $\ell^2$ adds two logarithmic powers inside the braces.
\end{proof}
For $m\asymp n$ the geometric bound becomes
\[
 \rho_{n,m}\le C_q\left[n^{-1}+
 \left\{\frac{p^3(\log(2n))^{17}}{n}\right\}^{1/14}\right]\wedge1.
\]
Thus $p^3(\log n)^{17}=o(n)$ is a concrete sufficient condition. More generally, \eqref{eq:geo} tends to zero if
\[
 \frac{p\,n^{2/3}(\log n)^{17/3}}m\longrightarrow0.
\]
These are conservative sufficient conditions, not necessary ones. In the iid bounded-memory case, the corresponding logarithmic exponent $17$ is replaced by $13$. The general theorem can also allow arbitrarily large ambient dimension: if $X_t=v_p\xi_t$ for a nonzero deterministic vector $v_p$ and a scalar causal process $\xi_t$, then $\kappa$, $\chi$, and $\Theta_q(\ell)/D$ are independent of $\norm{v_p}_2$ and $p$. Under uniform scalar assumptions, no restriction on $p$ is then imposed by the bound.

\paragraph{How to verify the scale assumptions.}
For example, if
\[
 K\le C\sqrt p,\qquad D\le C\sqrt p,\qquad
 cI_p\preceq V_m\preceq CI_p,
\]
then $D\ge\sqrt{\tr V_m}\ge c'\sqrt p$ (proved below), and consequently $\kappa\le C'$ and $\chi\le C'\sqrt p$. These sufficient spectral conditions are stronger than the theorem itself requires. Independent Rademacher coordinates give a simple non-Gaussian example with $V_m=I_p$, $K=\sqrt p$, and $D=\sqrt{2p}$.

\begin{corollary}[Polynomial decay]\label{cor:poly}
Suppose $\Theta_q(\ell)/D\le C\ell^{-\alpha}$, $\kappa\le C$, $\chi\le C\sqrt p$, $p\lesssim n^\pi$, and $m\asymp n^\beta$, where $0<\beta\le1$ and $\pi\ge0$. For $\ell=\lceil n^b\rceil$ and $r=n^{-s}$, $b,s>0$, Theorem~\ref{thm:main} gives
\begin{align}\label{eq:poly}
 \rho_{n,m}\le C_q\big[&n^{-s}
 +n^{(1+2b+3\pi/2-3\beta/2)/7}(\log(2n))^{13/14}\notag\\
 &+n^{\pi/4+\beta/4+(1+s)/(2q)-\alpha b/2}
       (\log(2n))^{3/4}\big]\wedge1.
\end{align}
In particular, it suffices that
\[
 \frac{(\pi+\beta)/2+(1+s)/q}{\alpha}<b<
 \frac{3\beta-2-3\pi}{4}.
\]
Constants in this corollary may depend on the fixed exponents and the uniform assumption constants.
\end{corollary}
\begin{proof}
Substitute the stated polynomial bounds into \eqref{eq:main}, using $N\le n$ and $\Lambda\lesssim\log(2n)$.
\end{proof}
For bounded $\kappa,\chi$ and $m\asymp n$ (including fixed $p$ with nondegenerate scale), consistency is therefore available whenever
\[
 \alpha>2+4/q.
\]
An explicit balanced choice is
\[
 \gamma=\frac{\alpha/2-1-2/q}{7\alpha+4+2/q}>0,
 \quad r=n^{-\gamma},\quad
 b=\frac14-\frac72\gamma,\quad \ell=\lceil n^b\rceil.
\]
All three polynomial exponents in \eqref{eq:poly} then equal $-\gamma$, yielding
\[
 \rho_{n,m}=O\big(n^{-\gamma}(\log(2n))^{13/14}\big).
\]
Again, this decay threshold and rate belong to this proof method; they are not asserted to be sharp.

\subsection{Effective rank and strong common factors}\label{sec:effective-rank}
The ambient-dimension conditions above describe a roughly isotropic covariance regime. They need not be appropriate when a small number of directions account for most of the noise variation. Define
\begin{equation}\label{eq:effective-rank}
 r_{2,m}=\frac{\{\tr(V_m)\}^2}{\tr(V_m^2)},\qquad
 a_m=\frac{D^2}{\tr(V_m)}.
\end{equation}
Since $V_m\succeq0$ and $\nu_m>0$, its eigenvalues give
$1\le r_{2,m}\le\operatorname{rank}(V_m)\le p$.
The variance inequality \eqref{eq:trace} gives $a_m\ge1$, and direct substitution yields the exact identity
\begin{equation}\label{eq:chi-effective}
 \chi=a_m\sqrt{r_{2,m}/2}.
\end{equation}
Thus $a_m$ measures the gap between the dependence bound and the actual window variance, while $r_{2,m}$ describes the covariance geometry. A bounded effective rank alone is insufficient if $a_m$ or $\kappa$ diverges.

\begin{corollary}[Effective-rank interpretation]\label{cor:effective-rank}
Suppose the assumptions of Theorem~\ref{thm:main} hold and $a_m,\kappa\le C$ uniformly. If the process has memory length $\ell_0$, then
\begin{equation}\label{eq:effective-finite}
 \rho_{n,m}\le C_q\left[n^{-1}+
 \left\{\frac{n\ell_0^2 r_{2,m}^{3/2}(\log(2n))^{13/2}}
 {m^{3/2}}\right\}^{1/7}\right]\wedge1.
\end{equation}
If instead $\Theta_q(\ell)/D\le C e^{-c\ell}$ and $r_{2,m}$ grows at most polynomially in $n$, then
\begin{equation}\label{eq:effective-geo}
 \rho_{n,m}\le C_q\left[n^{-1}+
 \left\{\frac{n r_{2,m}^{3/2}(\log(2n))^{17/2}}
 {m^{3/2}}\right\}^{1/7}\right]\wedge1.
\end{equation}
Here constants may depend on the uniform bounds, the geometric decay constants, and the polynomial growth exponent of $r_{2,m}$, but not on $p$. In particular, for $m\asymp n$, the geometric bound tends to zero if
\[
 r_{2,m}^3(\log n)^{17}=o(n).
\]
For bounded $\ell_0$, the finite-memory counterpart has logarithmic exponent $13$. No restriction on the growth of $p$ is needed beyond the displayed scale assumptions.
\end{corollary}
\begin{proof}
Identity~\eqref{eq:chi-effective} implies $\chi\le C\sqrt{r_{2,m}}$. In Theorem~\ref{thm:main}, take $r=n^{-1}$; then $\Lambda\le C\log(2n)$. For finite memory choose $\ell=\ell_0$, making the tail term zero. For geometric decay choose $\ell=\lceil C_0\log(2n)\rceil$. Since $m\le n/2$, $N\le n$, and $r_{2,m}$ has polynomial growth, sufficiently large fixed $C_0$ makes the memory-tail term at most $n^{-1}$. Substitution proves both bounds. For $m\asymp n$, the second term in \eqref{eq:effective-geo} equals, up to a constant,
$\{r_{2,m}^3(\log(2n))^{17}/n\}^{1/14}$.
This is a re-expression of the main bound, not a sharper Gaussian approximation theorem.
\end{proof}

\begin{theorem}[A full-rank factor model]\label{thm:factor-example}
Let $U_t=\mathbf1_p f_t+e_t$, where $(f_t,e_t)$ are iid over time, $f_t,e_{t1},\ldots,e_{tp}$ are mutually independent, centered, and have variance one. Suppose for a fixed $q\ge3$ that
\[
 \|f_t\|_{L^q}+\max_{j\le p}\|e_{tj}\|_{L^q}\le M
\]
with $M$ independent of $n,p$. First let $X_t=U_t$. Then
\begin{equation}\label{eq:factor-scales}
 V_m=B_p:=\mathbf1_p\mathbf1_p^\top+I_p,\quad
 D^2=4p,\quad
 \nu_m=\sqrt{2(p^2+3p)},\quad
 K\asymp\sqrt p,
\end{equation}
and
\[
 a_m=2,\qquad r_{2,m}=\frac{4p}{p+3},\qquad
 \chi=\frac{4p}{\sqrt{2(p^2+3p)}}.
\]
Consequently $a_m,\kappa,\chi$ are uniformly bounded, even if $p$ grows arbitrarily fast.

More generally, let
\begin{equation}\label{eq:factor-ma}
 X_t=\frac{U_t+\theta U_{t-1}}{\sqrt{1+\theta^2}},\qquad
 |\theta|\le\theta_0<1.
\end{equation}
This process has memory length two and satisfies
\begin{align}\label{eq:factor-ma-scales}
 V_m&=v_m(\theta)B_p,
 &v_m(\theta)&=1+\frac{2\theta}{1+\theta^2}
                  \left(1-\frac{3}{2m}\right),\notag\\
 D^2&=\frac{4p(1+|\theta|)^2}{1+\theta^2},
 &\nu_m&=v_m(\theta)\sqrt{2(p^2+3p)}.
\end{align}
Its $a_m,\kappa,\chi$ remain uniformly bounded in $m,n,p$ and $\theta$. Thus for either model, if $m\asymp n$, the oracle approximation obeys
\begin{equation}\label{eq:factor-rate}
 \rho_{n,m}\le C_q\left[n^{-1}+
 \left\{\frac{(\log(2n))^{13}}{n}\right\}^{1/14}\right]\wedge1
\end{equation}
uniformly in the ambient dimension.

For a Gaussian window vector $G_p\sim N(0,V_m)$ in either model, as $p\to\infty$,
\begin{equation}\label{eq:factor-nonnormal}
 \frac{\|G_p\|_2^2-\tr(V_m)}{\sqrt{2\tr(V_m^2)}}
 \ \Rightarrow\ \frac{Z^2-1}{\sqrt2},\qquad Z\sim N(0,1).
\end{equation}
In particular, the standardized single-window quadratic form is not asymptotically Gaussian.
\end{theorem}
\begin{proof}
Independence gives $\Cov(U_t)=B_p$, whose eigenvalues are $p+1$ and $1$ with multiplicity $p-1$. Hence
$\tr(B_p)=2p$ and $\tr(B_p^2)=p^2+3p$.
The normalized MOSUM weights have sum of squares one, so iid observations have window covariance $B_p$. Replacing the entire innovation $(f_0,e_0)$ by an independent copy gives
$\delta_2(0)^2=2\E\|U_0\|_2^2=4p$ and $\delta_2(k)=0$ for $k\ge1$.

For the moment bound, the triangle inequality and Minkowski's inequality in $L^{q/2}$ yield
\[
 \|U_0\|_{q,2}
 \le\sqrt p\|f_0\|_{L^q}
     +\left(\sum_{j=1}^p\|e_{0j}\|_{L^q}^2\right)^{1/2}
 \le M\sqrt p.
\]
Also $K\ge\|U_0\|_{2,2}=\sqrt{2p}$, proving the claimed scale. This verifies all iid assertions, including finite $q$-moment dependence measures.

For \eqref{eq:factor-ma}, the only nonzero lag covariances are
$\Gamma(0)=B_p$ and
$\Gamma(1)=\Gamma(-1)=\theta B_p/(1+\theta^2)$.
If $a_t$ are the $2m$ normalized contrast weights, then
\[
 \sum_t a_t^2=1,\qquad
 \sum_t a_ta_{t+1}=\frac{2(m-1)-1}{2m}=1-\frac{3}{2m}.
\]
Expanding the covariance of the weighted sum proves the formula for $V_m$. The innovation-replacement coefficients are
$\delta_2(0)=2\sqrt{p/(1+\theta^2)}$,
$\delta_2(1)=2|\theta|\sqrt{p/(1+\theta^2)}$, and zero thereafter, giving $D$.
The same moment argument shows $K\le C M\sqrt p$, while
$K\ge\sqrt{\tr\Gamma(0)}=\sqrt{2p}$.
Because $-1/2\le1-3/(2m)<1$ for $m\ge1$,
\[
 0<1-\frac{2\theta_0}{1+\theta_0^2}
 \le v_m(\theta)
 \le1+\frac{2\theta_0}{1+\theta_0^2}.
\]
These bounds establish uniform control of all scales; $r_{2,m}=4p/(p+3)$ is unchanged by scalar multiplication of $B_p$. Applying \eqref{eq:effective-finite} with memory length at most two and $m\asymp n$ proves \eqref{eq:factor-rate}.

Finally, diagonalize $V_m$. Its scalar multiplier cancels from the standardized quadratic form, whose distribution is
\[
 \frac{(p+1)(Z_1^2-1)+\sum_{j=2}^p(Z_j^2-1)}
      {\sqrt{2(p^2+3p)}},
\]
where the $Z_j$ are independent standard Gaussian variables. The variance of the second summand after normalization is $(p-1)/(p^2+3p)\to0$, whereas the first coefficient tends to $1/\sqrt2$. This proves \eqref{eq:factor-nonnormal}.
\end{proof}

The model is full rank and has nonvanishing pairwise cross-sectional correlation, so it goes beyond a purely rank-one embedding. Equation~\eqref{eq:factor-nonnormal} explains why temporal Gaussianization of the window vectors can be useful when a cross-sectional normal approximation to their quadratic forms is inappropriate. It is a single-window distributional distinction, not a proof of uniformly superior power or of failure of every competing maximum-calibration method. The dimension-free conclusion in \eqref{eq:factor-rate} concerns the oracle approximation; feasible covariance estimation must still be justified with its own error bounds.

\section{Oracle testing and detection power}
Write $\eta_{n,m}$ for any upper bound supplied by Theorem~\ref{thm:main}, capped at one. Let $c_\alpha$ be the $(1-\alpha)$ quantile of $T_Z$, $0<\alpha<1$. Under $\nu_m>0$, $T_Z$ has a continuous distribution, strictly increasing on $(0,\infty)$. To see strict increase, express it as a nonzero seminorm of a finite-dimensional standard Gaussian vector: every nonempty annulus of positive radii has positive Gaussian measure. Consequently $\Pp(T_Z>c_\alpha)=\alpha$.

\begin{theorem}[Oracle level and power]\label{thm:test}
The test rejecting $H_0$ when $T_Y>c_\alpha$ satisfies
\[
 |\Pp_{H_0}(T_Y>c_\alpha)-\alpha|\le\eta_{n,m}.
\]
For any deterministic mean sequence, put $A_\mu=\max_i\norm{S_i^\mu}_2$. If $A_\mu>c_\alpha+c_\beta$, then
\[
 \Pp(T_Y>c_\alpha)\ge1-\beta-\eta_{n,m}.
\]
Moreover,
\begin{equation}\label{eq:critical-upper}
 c_u\le D\{1+\sqrt{2\log(N/u)}\},\qquad 0<u<1.
\end{equation}
\end{theorem}
\begin{proof}
The level assertion follows from $T_Y=T_X$ under $H_0$ and \eqref{eq:rho}. For power, $T_Y\ge A_\mu-T_X$, and $\Pp(T_X\le c_\beta)\ge1-\beta-\eta_{n,m}$. The upper bound follows from $\tr V_m\le D^2$, Gaussian concentration of each norm, and a union bound; these facts are proved in the appendix.
\end{proof}

For a single change $\tau\in I$ with jump $d$, the maximal mean contrast is $\sqrt{m/2}\norm d_2$. Thus an explicit sufficient signal condition is
\[
 \sqrt{m/2}\norm d_2>
 D\{2+\sqrt{2\log(N/\alpha)}+\sqrt{2\log(N/\beta)}\}.
\]
This condition comes from a uniform norm envelope and is conservative. In particular, it is not claimed to recover the optimal dense-signal detection boundary.

\subsection{A sharper Gaussian envelope and a dense-signal benchmark}
The trace and largest eigenvalue of the window covariance play different roles in a Gaussian norm. Keeping them separate improves the critical-value bound without changing the procedure.

\begin{corollary}[Trace--spectral critical-value bound]\label{cor:critical-spectral}
For $0<u<1$,
\begin{equation}\label{eq:critical-spectral}
 c_u\le \sqrt{\tr V_m}
       +\sqrt{2\norm{V_m}_{\rm op}\log(N/u)}.
\end{equation}
Consequently the power conclusion of Theorem~\ref{thm:test} holds whenever
\[
 A_\mu>
 2\sqrt{\tr V_m}
 +\sqrt{2\norm{V_m}_{\rm op}\log(N/\alpha)}
 +\sqrt{2\norm{V_m}_{\rm op}\log(N/\beta)}.
\]
The bound remains valid when $V_m$ is singular.
\end{corollary}
\begin{proof}
For one window, write $S_i^Z=V_m^{1/2}G$, with $G$ standard Gaussian. The map $G\mapsto\norm{V_m^{1/2}G}_2$ is $\sqrt{\norm{V_m}_{\rm op}}$-Lipschitz, and Jensen's inequality gives $\E\norm{S_i^Z}_2\le\sqrt{\tr V_m}$. Gaussian concentration therefore yields
\[
 \Pp\!\left\{\norm{S_i^Z}_2>
 \sqrt{\tr V_m}+\sqrt{2\norm{V_m}_{\rm op}x}\right\}\le e^{-x}.
\]
Apply a union bound over the $N$ windows with $x=\log(N/u)$. The quantile bound follows, and its substitution into Theorem~\ref{thm:test} proves the power assertion. No inverse covariance is used.
\end{proof}

For $V_m=I_p$, this bound replaces a critical-value envelope of order $\sqrt{p\log N}$ by $\sqrt p+\sqrt{\log N}$, at fixed tail probability. Nevertheless, the triangle-inequality power argument still pays for the baseline $\sqrt p$ norm. The following elementary calculation isolates that remaining loss.

\begin{proposition}[Known-window isotropic Gaussian benchmark]\label{prop:known-window-power}
Suppose the noise observations are iid $N(0,I_p)$ and a single change has known location $\tau\in I$ and jump $d$. Put
\[
 Q_\tau=\norm{S_\tau^Y}_2^2,\qquad
 \lambda=\frac m2\norm d_2^2,\qquad
 t_\alpha=\sqrt{2p/\alpha}.
\]
The test that rejects when $Q_\tau>p+t_\alpha$ has null rejection probability at most $\alpha$. If $\lambda>t_\alpha$, its power is at least
\begin{equation}\label{eq:known-window-power}
 1-\min\left\{1,\frac{2p+4\lambda}{(\lambda-t_\alpha)^2}\right\}.
\end{equation}
For fixed $\alpha$, its power tends to one whenever $\lambda/\sqrt p\to\infty$.
\end{proposition}
\begin{proof}
The normalization of the adjacent-window contrast gives
$S_\tau^Y\sim N(\sqrt{m/2}\,d,I_p)$. Write this vector as $G+a$, where $G\sim N(0,I_p)$ and $\norm a_2^2=\lambda$. Direct expansion gives
\[
 \E\norm{G+a}_2^2=p+\lambda,\qquad
 \operatorname{Var}(\norm{G+a}_2^2)=2p+4\lambda.
\]
The covariance between $\sum_j(G_j^2-1)$ and $2\sum_j a_jG_j$ vanishes by the zero third moments of centered Gaussian variables. Under the null, Chebyshev's inequality gives
$\Pp(Q_\tau>p+t_\alpha)\le2p/t_\alpha^2=\alpha$.
Under the alternative, the event $Q_\tau\le p+t_\alpha$ implies
$|Q_\tau-(p+\lambda)|\ge\lambda-t_\alpha$, so a second application of Chebyshev proves \eqref{eq:known-window-power}. If $\lambda/\sqrt p\to\infty$, then $\lambda\to\infty$, $t_\alpha/\lambda\to0$, and $(2p+4\lambda)/\lambda^2\to0$.
\end{proof}

This benchmark concerns one known window with Gaussian independent noise; it is not a detection-boundary theorem for the scanned dependent model. It shows that a sufficient squared-signal scale $m\norm d_2^2\gg\sqrt p$ is possible in that benchmark, whereas the uniform norm-envelope proof requires a scale at least comparable to $p$, before scan terms. A sharper analysis of the proposed scan should exploit
\[
 \norm{S_i^\mu+S_i^X}_2^2-\tr V_m
 =\norm{S_i^\mu}_2^2+2\langle S_i^\mu,S_i^X\rangle
   +\{\norm{S_i^X}_2^2-\tr V_m\}.
\]
The signal, linear fluctuation, and centered quadratic fluctuation can then be studied separately. Likewise, local differences of squared contrasts near a change should replace two separate global noise-envelope bounds in a refined localization argument. Such dependent, uniformly scanned power and local-inference results are not established by Proposition~\ref{prop:known-window-power}.

\section{Feasible Gaussian calibration}\label{sec:feasible}
Let $\Sigma_n=\Cov((X_1^\top,\ldots,X_n^\top)^\top)$ and suppose $\widehat\Sigma_n\succeq0$ is computed from the data. Conditional on the data, generate $\widehat Z\sim N(0,\widehat\Sigma_n)$ and compute its MOSUM maximum. Denote its conditional distribution function by $\widehat F$ and its $(1-\alpha)$ quantile by $\widehat c_\alpha$. This definition is the ideal conditional quantile; finite simulation error is addressed below.

\begin{theorem}[Covariance perturbation and random critical values]\label{thm:plugin}
Under $H_0$, suppose
\[
 \Pp(\norm{\widehat\Sigma_n-\Sigma_n}_{\rm op}>\delta)\le\beta.
\]
For $0<r<1/2$ set $\Lambda=\log(2N/r)$ and
\[
 h=\sqrt{p\delta}(1+\sqrt{2\Lambda}),\quad
 R=D(1+\sqrt{2\Lambda}),\quad L=\log(2N),
\]
\begin{equation}\label{eq:plugin-error}
 d_\delta=\min\left\{1,\ r+C_S\sqrt{h(2R+h)L/\nu_m}\right\},
 \qquad C_S=2(2+\sqrt2).
\end{equation}
On the covariance-estimation event, $\sup_z|\widehat F(z)-\Pp(T_Z\le z)|\le d_\delta$.
If $d_\delta<\min(\alpha,1-\alpha)$, then
\begin{equation}\label{eq:plugin-level}
 |\Pp_{H_0}(T_Y>\widehat c_\alpha)-\alpha|
 \le\eta_{n,m}+d_\delta+\beta.
\end{equation}
No independence between the statistic and the covariance estimator is required. If $u=\sqrt{p\delta}/D\le1$, a simpler bound is
\[
 d_\delta\le C\{r+\sqrt\chi\,(p\delta/D^2)^{1/4}\Lambda\}\wedge1.
\]
\end{theorem}
\begin{proof}
On the good event, couple the Gaussian arrays as $Z=\Sigma_n^{1/2}G$ and $\widehat Z=\widehat\Sigma_n^{1/2}G$. The operator square-root inequality gives
\[
 \norm{\widehat\Sigma_n^{1/2}-\Sigma_n^{1/2}}_{\rm op}\le\sqrt\delta.
\]
For completeness, $A\preceq B+\delta I$ implies $\sqrt A\preceq\sqrt{B+\delta I}\preceq\sqrt B+\sqrt\delta I$, and the reverse inequality follows by interchanging $A,B$. Square-root operator monotonicity follows, for example, by integrating the order-preserving functions $A(A+tI)^{-1}$ against $t^{-1/2}dt/\pi$.

The normalized contrast map $W_i:\R^{np}\to\R^p$ satisfies $W_iW_i^\top=I_p$. Therefore the covariance trace of $W_i(\widehat Z-Z)$ is at most $p\delta$. Gaussian concentration and a union bound show that the two maxima differ by at most $h$ except with probability $r/2$. The true Gaussian maximum exceeds $R$ with probability at most $r/2$. The quadratic anti-concentration bound, after squaring intervals of length $h$, now gives \eqref{eq:plugin-error}.

Let $F$ denote the true Gaussian distribution function and $u_0=1-\alpha$. The quantile inequalities $\widehat F(\widehat c_\alpha-)\le u_0\le\widehat F(\widehat c_\alpha)$, together with continuity of $F$, imply
\[
 F(\widehat c_\alpha)\in[u_0-d_\delta,u_0+d_\delta]
\]
on the good event, even if $\widehat F$ has atoms. Strict increase of $F$ brackets the random quantile between the two deterministic quantiles $F^{-1}(u_0-d_\delta)$ and $F^{-1}(u_0+d_\delta)$. Sandwiching the rejection event, allowing failure probability $\beta$, and applying the noise approximation at these deterministic thresholds proves \eqref{eq:plugin-level}. This argument, rather than conditioning the observed test statistic on its covariance estimate, justifies using the same data. The simplified bound follows by substitution and $u\le1$.
\end{proof}

\subsection{A positive semidefinite estimator from the observed series}
Banding and tapering are established approaches to temporal covariance regularization~\cite{WuPourahmadi2009,XiaoWu2012}. We give the bound needed for our block-valued estimator directly, retaining its dependence on the Euclidean moment and dependence measures.

Under $H_0$, let $U_t=Y_t-\overline Y=X_t-\overline X$, and define biased sample autocovariances
\[
 \widehat\Gamma(h)=\frac1n\sum_{t=h+1}^nU_tU_{t-h}^\top,
 \quad 0\le h<n,\qquad \widehat\Gamma(-h)=\widehat\Gamma(h)^\top.
\]
For an integer bandwidth $1\le H\le n$, define the $np\times np$ block matrix
\begin{equation}\label{eq:bartlett}
 (\widehat\Sigma_n)_{st}=w_H(s-t)\widehat\Gamma(s-t),
 \qquad w_H(h)=(1-|h|/H)_+.
\end{equation}
The denominator $n$ in each lag estimate is important for positive semidefiniteness.

\begin{theorem}[Primitive covariance-estimation bound]\label{thm:cov}
Suppose $K_4=\norm{X_0}_{4,2}<\infty$ and $D_4=\sum_{k\ge0}\delta_4(k)<\infty$. Put $\Gamma(h)=\E X_tX_{t-h}^\top$ and
\[
 B_H=\sum_{h\in\mathbb Z}\min(1,|h|/H)\norm{\Gamma(h)}_{\rm op}.
\]
The estimator \eqref{eq:bartlett} is positive semidefinite and, under $H_0$,
\begin{equation}\label{eq:cov-rate}
 \E\norm{\widehat\Sigma_n-\Sigma_n}_{\rm op}
 \le C\{HK_4D_4/\sqrt n+HD^2/n+B_H\}=:a_{n,H}.
\end{equation}
Consequently Theorem~\ref{thm:plugin} applies with $\delta=a_{n,H}/\beta$. Also,
\begin{equation}\label{eq:bias-physical}
 B_H\le2D\sum_{j\ge1}\min(1,j/H)\delta_2(j).
\end{equation}
\end{theorem}
\begin{proof}
Extend $U_t$ by zero outside $1,\ldots,n$. For arbitrary vectors $a_1,\ldots,a_n$, the quadratic form of the untapered block Toeplitz estimate can be written as
\[
 \sum_{s,t}a_s^\top\widehat\Gamma(s-t)a_t
 =\frac1n\sum_{k\in\mathbb Z}\left(\sum_s a_s^\top U_{k+s}\right)^2\ge0.
\]
The Bartlett matrix $(w_H(s-t))_{s,t}$ is itself a Gram matrix of normalized length-$H$ indicator vectors. Multiplying the blocks by its entries preserves positive semidefiniteness, by the Schur product theorem or directly by tensor-product Gram representations.

Let $\widetilde\Gamma(h)=n^{-1}\sum_{t=h+1}^nX_tX_{t-h}^\top$. Regard the centered outer products as random vectors in the Hilbert space of matrices with Frobenius norm. Their innovation-coupling coefficients at lag $k$ are bounded by
\[
 K_4\{\delta_4(k)+\boldsymbol1_{\{k\ge h\}}\delta_4(k-h)\}.
\]
This follows from $ab^\top-cd^\top=(a-c)b^\top+c(b-d)^\top$ and H\"older's inequality. The sum of these coefficients is at most $2K_4D_4$. The weighted-sum variance inequality proved in the appendix therefore yields
\[
 \E\norm{\widetilde\Gamma(h)-(1-h/n)\Gamma(h)}_{\rm op}
 \le\frac{2K_4D_4}{\sqrt n}.
\]
Expanding the sample-centering terms and applying Cauchy--Schwarz with
$\norm{\overline X}_{2,2}\le D/\sqrt n$ and the same bound for each partial average with denominator $n$ gives
\[
 \E\norm{\widehat\Gamma(h)-\widetilde\Gamma(h)}_{\rm op}\le3D^2/n.
\]
The operator norm of a block Toeplitz error is at most the sum of its lag operator norms: write it as a sum of shift matrices tensored with lag blocks. Summing the random bounds over $|h|<H$ produces the first two terms in \eqref{eq:cov-rate}. For the deterministic bias,
\[
 1-w_H(h)(1-|h|/n)\le2\min(1,|h|/H),
\]
including the omitted lags. This gives the $B_H$ term.

Finally the martingale projection expansion implies
$\norm{\Gamma(h)}_{\rm op}\le\sum_{s\ge0}\delta_2(s)\delta_2(s+h)$ for $h\ge0$. Multiply by $\min(1,h/H)$, sum over positive and negative lags, use $h\le s+h$, and sum the first factor to obtain \eqref{eq:bias-physical}. Markov's inequality completes the probability assertion.
\end{proof}

If $\Theta_2(j)\lesssim D j^{-a}$, summation by parts in \eqref{eq:bias-physical} gives $B_H\lesssim D^2H^{-1}$ for $a>1$, $D^2H^{-1}\log(eH)$ for $a=1$, and $D^2H^{-a}$ for $0<a<1$. For a concrete feasible regime, assume fixed $p$, uniformly bounded $K_4,D_4$, a uniform lower bound $\nu_m\ge c_0>0$, and $\Theta_4(\ell)\le C e^{-c_1\ell}$ with fixed positive constants. Take $H\asymp n^{1/4}$ and $\beta=r=n^{-1/20}$. Then $\delta=O(n^{-1/5})$ and $d_\delta=O(n^{-1/20}\log n)$. If also $m\asymp n$, these assumptions imply bounded $\kappa,\chi$ and the approximation rate gives an overall null size error $O(n^{-1/20}\log n)$. This supplies one fully explicit feasible regime. Growing-dimensional regimes follow by substituting their $K_4,D_4,D,\nu_m$ into the same bounds; covariance estimation can impose stronger restrictions than the oracle theorem.

\subsection{Residual covariance calibration under changing means}\label{sec:residual}
Global demeaning does not remove a changing mean. The following result quantifies the additional error when the covariance estimate is formed from residuals of a preliminary mean fit. It permits a fit computed from the same observations. It is a conditional reduction to the accuracy of that fit, rather than a guarantee for an unspecified segmentation algorithm.

For arbitrary preliminary estimates $\widehat\mu_1,\ldots,\widehat\mu_n$, set
\[
 R_t=Y_t-\widehat\mu_t,\quad
 e_\mu=\left\{\frac1n\sum_{t=1}^n\norm{\widehat\mu_t-\mu_t}_2^2\right\}^{1/2},\quad
 M_X=\left\{\frac1n\sum_{t=1}^n\norm{X_t}_2^2\right\}^{1/2}.
\]
Let $\widehat\Sigma_n^R$ be the Bartlett estimator in \eqref{eq:bartlett} with $U_t=R_t-\overline R$, and let $\widehat\Sigma_n^X$ denote the same estimator computed from the unobserved $X_t-\overline X$.

\begin{theorem}[Deterministic residual contamination and calibration]\label{thm:residual}
For every observed array and every preliminary mean fit,
\begin{equation}\label{eq:residual-deterministic}
 \norm{\widehat\Sigma_n^R-\widehat\Sigma_n^X}_{\rm op}
 \le H(2M_Xe_\mu+e_\mu^2).
\end{equation}
Both estimators are positive semidefinite. Under the noise assumptions of Theorem~\ref{thm:cov}, suppose deterministic numbers $e_n,M_n\ge0$ satisfy
\[
 \Pp_\mu(e_\mu>e_n)\le\beta_\mu,\qquad
 \Pp_\mu(M_X>M_n)\le\beta_M.
\]
For any $0<\beta_0<1$, define
\begin{equation}\label{eq:residual-delta}
 \delta_n=\frac{a_{n,H}}{\beta_0}+H(2M_ne_n+e_n^2),
 \qquad \beta_* =\beta_0+\beta_\mu+\beta_M.
\end{equation}
Then, for an arbitrary deterministic piecewise-constant mean sequence,
\[
 \Pp_\mu\!\left(\norm{\widehat\Sigma_n^R-\Sigma_n}_{\rm op}>\delta_n\right)
 \le\beta_*.
\]
Let $\widehat c_\alpha^R$ be the ideal conditional Gaussian critical value based on $\widehat\Sigma_n^R$, and let $d_{\delta_n}$ be as in \eqref{eq:plugin-error}. If $d_{\delta_n}<\min(\alpha,1-\alpha)$, then
\begin{equation}\label{eq:residual-envelope}
 \left|\Pp_\mu(T_X>\widehat c_\alpha^R)-\alpha\right|
 \le \eta_{n,m}+d_{\delta_n}+\beta_*.
\end{equation}
In particular, the noise-envelope event needed for the deterministic confidence-set results has probability at least $1-\alpha-\eta_{n,m}-d_{\delta_n}-\beta_*$. This is a statement about $T_X$ under the alternative model; the observed maximum $T_Y$ includes the mean signal.
\end{theorem}

\begin{proof}
Write $b_t=\mu_t-\widehat\mu_t$, $u_t=X_t-\overline X$, and $v_t=b_t-\overline b$. Then $R_t-\overline R=u_t+v_t$. Centering is an orthogonal projection in the finite-dimensional Hilbert space of vector arrays, so
\[
 \frac1n\sum_t\norm{u_t}_2^2\le M_X^2,
 \qquad \frac1n\sum_t\norm{v_t}_2^2\le e_\mu^2.
\]
For $0\le h<n$, expansion of the lag covariance difference gives
\[
 \widehat\Gamma^R(h)-\widehat\Gamma^X(h)
 =\frac1n\sum_{t=h+1}^n
 \{u_tv_{t-h}^{\top}+v_tu_{t-h}^{\top}+v_tv_{t-h}^{\top}\}.
\]
The operator norm of an outer product $ab^\top$ equals $\norm a_2\norm b_2$. Applying Cauchy--Schwarz to each of the three sums, and bounding the sums over the restricted index sets by the corresponding full sums, yields
\[
 \norm{\widehat\Gamma^R(h)-\widehat\Gamma^X(h)}_{\rm op}
 \le2M_Xe_\mu+e_\mu^2.
\]
The same bound holds for negative lags by transposition. A block Toeplitz matrix is a sum of lag-shift matrices tensored with its lag blocks, and each lag-shift matrix has operator norm at most one. Since $H$ is an integer and $1\le H\le n$,
\[
 \sum_{h=-(H-1)}^{H-1}w_H(h)
 =1+2\sum_{h=1}^{H-1}(1-h/H)=H.
\]
The triangle inequality proves \eqref{eq:residual-deterministic}. Positive semidefiniteness follows from the same Gram-matrix argument as in Theorem~\ref{thm:cov}, which holds for every centered input array.

Although $\widehat\Sigma_n^X$ is unobservable, its distribution depends only on the stationary noise. Thus Theorem~\ref{thm:cov} gives
\[
 \E_\mu\norm{\widehat\Sigma_n^X-\Sigma_n}_{\rm op}\le a_{n,H}
\]
under every deterministic mean sequence. Markov's inequality, \eqref{eq:residual-deterministic}, and a union bound prove the probability bound in \eqref{eq:residual-delta}. Neither independence of the preliminary fit nor sample splitting is used.

The Gaussian comparison portion of Theorem~\ref{thm:plugin} is deterministic on the covariance-estimation event and remains applicable here. On that event, its quantile argument gives
\[
 c_{\alpha+d_{\delta_n}}\le\widehat c_\alpha^R
 \le c_{\alpha-d_{\delta_n}},
\]
where $c_u$ is the upper-$u$ Gaussian quantile. The law of $T_X$ is unchanged by the deterministic mean, and its distribution is within $\eta_{n,m}$ of the Gaussian law. Bracketing the exceedance event by these deterministic thresholds and allowing covariance-event failure probability $\beta_*$ proves \eqref{eq:residual-envelope}.
\end{proof}

For example, with fixed $p$, uniformly bounded $K_4,D_4$, $\nu_m$ bounded below, $B_H=O(H^{-1})$, and $H\asymp n^{1/4}$, a preliminary fit satisfying $e_\mu=O_{\Pp}(n^{-1/2})$ gives
\[
 \norm{\widehat\Sigma_n^R-\Sigma_n}_{\rm op}=O_{\Pp}(n^{-1/4}),
\]
because $M_X=O_{\Pp}(1)$ and Theorem~\ref{thm:cov} gives the same order for the noise covariance estimate. Taking $\delta_n=n^{-1/5}$ and $r=n^{-1/20}$ in the Gaussian comparison then makes $d_{\delta_n}=O(n^{-1/20}\log n)$ and the covariance-event failure probability tend to zero. If also $\eta_{n,m}\to0$, the residual critical value yields asymptotically valid noise-envelope coverage under the alternative. The asserted preliminary-fit rate is an additional assumption, not a rate established here for the suppression estimator.

More generally, a sufficient target for growing-dimensional residual calibration is
\[
 \frac{a_{n,H}}{\beta_0}+H(2M_ne_n+e_n^2)
 =o\!\left(\frac{D^2}{p\chi^2\Lambda^4}\right),
 \qquad \beta_*+r+\eta_{n,m}\longrightarrow0,
\]
with $\Lambda=\log(2N/r)$. This follows by substitution into the simplified comparison bound in Theorem~\ref{thm:plugin}. It makes the effect of mean-estimation error explicit, but can be restrictive. A practically useful procedure still requires a preliminary estimator whose accuracy is proved under the proposed change-point model.

\subsection{Implementation and interpretation}
Compute the observed contrasts using cumulative sums in $O(np)$ time. Under the null, form \eqref{eq:bartlett}, draw Gaussian vectors with that covariance, and recompute the same maximum. A direct dense factorization requires $O((np)^3)$ arithmetic and $O((np)^2)$ storage. A practical general implementation therefore needs a verified method exploiting block Toeplitz, spectral, or factor structure, or a separately justified alternative bootstrap. The experiments below simulate known model-specific Gaussian processes directly; they do not implement a general estimated-covariance factorization. No matrix inverse is required by the theory.

If $B$ independent Gaussian simulations are used to approximate the conditional distribution, its empirical distribution differs uniformly from the conditional law by at most $t$ with probability at least $1-2e^{-2Bt^2}$, by the Dvoretzky--Kiefer--Wolfowitz inequality with Massart's constant~\cite{massart1990}. Provided $d_\delta+t<\min(\alpha,1-\alpha)$, repeating the quantile argument replaces $d_\delta$ by $d_\delta+t$ and adds $2e^{-2Bt^2}$ to the size bound. Simulation randomness is conditional on the data, so the same conclusion follows after averaging.

The covariance estimator above is justified under $H_0$. Under alternatives, global demeaning leaves the changes in the residuals. Oracle power and confidence results below remain valid. Theorem~\ref{thm:residual} gives a sufficient covariance event under alternatives in terms of an explicit preliminary mean-fit guarantee; independent stationary noise training data provide another possible route. Neither guarantee is assumed for global demeaning alone.

\section{Multiple changes and simultaneous uncertainty}
Define the triangular kernel $h_m(u)=(m-|u|)_+/\sqrt{2m}$. Direct summation gives
\begin{equation}\label{eq:triangle}
 S_i^\mu=\sum_{k=1}^J h_m(i-\tau_k)d_k.
\end{equation}
Write $E=T_X$ and let $c\ge0$ be any threshold. All deterministic assertions in this section hold on the event $\mathcal E_c=\{E\le c\}$, even if $c$ is random. With $c=c_\alpha$, this event has probability at least $1-\alpha-\eta_{n,m}$. For a plug-in threshold with a covariance guarantee under the relevant model, its probability is at least $1-\alpha-\eta_{n,m}-d_\delta-\beta$ by the same deterministic-quantile sandwich applied to $E$.

If successive changes are separated by at least $2m$, their nonzero triangular supports do not overlap. Within change $k$'s support the mean norm is
\[
 g_i=H_k(1-|i-\tau_k|/m),\qquad H_k=\sqrt{m/2}\norm{d_k}_2.
\]
Everywhere $|F_i-g_i|\le E$, where $g_i=\norm{S_i^\mu}_2$.

\subsection{Single-change inference}
Suppose $J=1$ and $\tau\in I$. Let $\widehat\tau$ maximize $F_i$, with a deterministic tie rule, and put $F_{\max}=F_{\widehat\tau}$.
\begin{theorem}[Location and jump uncertainty]\label{thm:single}
On $\mathcal E_c$, if $H=\sqrt{m/2}\norm d_2>2c$, then
\begin{equation}\label{eq:localization}
 |\widehat\tau-\tau|\le2mc/H=2\sqrt{2m}\,c/\norm d_2.
\end{equation}
Without imposing a lower bound on the jump, define the integer confidence set
\[
 C_\tau=\begin{cases}
 I,&F_{\max}\le c,\\
 I\cap[\widehat\tau-r_\tau,\widehat\tau+r_\tau],&F_{\max}>c,
 \end{cases}
 \quad r_\tau=\left\lceil\frac{2mc}{F_{\max}-c}\right\rceil.
\]
The radius is defined only in the second case, where its denominator is positive. Then $\tau\in C_\tau$ on $\mathcal E_c$. In particular, for $c=c_\alpha$,
$\Pp(\tau\in C_\tau)\ge1-\alpha-\eta_{n,m}$. This is unconditional coverage under the single-change model, not coverage conditional on a rejection.
\end{theorem}
\begin{proof}
Maximality gives $F_{\widehat\tau}\ge F_\tau$, so $g_{\widehat\tau}\ge H-2c$. If $H>2c$, the maximizer lies in the triangular support and $H-g_{\widehat\tau}=H|\widehat\tau-\tau|/m\le2c$. If $F_{\max}>c$ without this signal condition, $g_{\widehat\tau}>0$ still forces membership in the support. The same inequality holds, and $H\ge F_{\max}-c>0$. Substitution gives the stated radius. The remaining case returns all admissible locations.
\end{proof}

\subsection{A suppression procedure for separated changes}
Initialize $A=\{i\in I:F_i>c\}$. While $A$ is nonempty, select a maximizer of $F_i$ over $A$, record it, and delete all remaining indices within distance $2m$ of the selected index. Finally sort the selected indices and denote them by $\widehat\tau_1<\cdots<\widehat\tau_{\widehat J}$.

\begin{theorem}[Recovery and simultaneous confidence sets]\label{thm:multi}
Suppose every $\tau_k\in I$, $\tau_{k+1}-\tau_k\ge3m$, and $H_{\min}>2c$. On $\mathcal E_c$, the procedure selects exactly $J$ changes and the sorted matching satisfies
\[
 |\widehat\tau_k-\tau_k|\le2mc/H_k,\qquad k=1,\ldots,J.
\]
Writing $P_k=F_{\widehat\tau_k}$, simultaneous location confidence sets are
\[
 C_k=I\cap\left[\widehat\tau_k-\left\lceil\frac{2mc}{P_k-c}\right\rceil,
 \widehat\tau_k+\left\lceil\frac{2mc}{P_k-c}\right\rceil\right].
\]
On the same event all jump magnitudes satisfy
\[
 \norm{d_k}_2\in\sqrt{2/m}\,[(P_k-c)_+,P_k+c],
\]
and, with $\widehat d_k=\sqrt{2/m}\,S_{\widehat\tau_k}^Y$,
\[
 \norm{\widehat d_k-d_k}_2\le3\sqrt{2/m}\,c.
\]
For the oracle threshold $c_\alpha$, all these assertions hold together with probability at least $1-\alpha-\eta_{n,m}$. No claim that the location sets are disjoint is made.
\end{theorem}
\begin{proof}
Outside the triangular supports the mean contrast is zero, hence $F_i\le c$. Every true center is a candidate since $F_{\tau_k}\ge H_k-c>c$. Each selected point lies strictly within $m$ of one true center. Deleting a radius $2m$ therefore removes that change's whole candidate support. It cannot delete another true center, whose distance from the selected point is greater than $3m-m=2m$. Inductively every unselected true center remains a candidate, and each support is selected exactly once. The selected maximum in each support is at least the value at its true center. The triangular argument in Theorem~\ref{thm:single} gives the localization bound and the location sets. Since each selected point lies within $m$ of its true center and centers are at least $3m$ apart, sorting preserves the matching.

The inequalities $H_k-c\le P_k\le H_k+c$ prove the magnitude intervals. Within a support,
\[
 \widehat d_k=(1-|\widehat\tau_k-\tau_k|/m)d_k
 +\sqrt{2/m}\,S_{\widehat\tau_k}^X.
\]
The noise term is bounded by $\sqrt{2/m}c$, and the shrinkage term is at most
$(2mc/H_k)\norm{d_k}_2/m=2\sqrt{2/m}c$. Adding them gives the vector ball. All conclusions use the same event, so no further multiple-testing correction is needed.
\end{proof}

If $\alpha_n\to0$, $\eta_{n,m}\to0$, the spacing condition holds, and $H_{\min}/c_{\alpha_n}\to\infty$, then $\Pp(\widehat J=J)\to1$ and
$\max_k|\widehat\tau_k-\tau_k|/m\to0$ in probability. A sufficient signal condition is
\[
 \frac{\sqrt m\min_k\norm{d_k}_2}{D\sqrt{\log(N/\alpha_n)}}\longrightarrow\infty.
\]
The resulting absolute localization bound is of order $\sqrt mD\sqrt{\log(N/\alpha_n)}/\min_k\norm{d_k}_2$. It is a uniform-envelope bound, not an optimal local rate. The spacing condition also restricts the number of recoverable changes at a given window length. Window selection is assumed deterministic; data-adaptive selection requires a joint multiscale calibration that is not established here.
\section{Reproducible numerical illustrations}
\subsection{Independent-coordinate oracle calibration}
We evaluated the oracle Gaussian-calibrated test at nominal level $0.05$ with $n=480$, $m=96$, and $p\in\{10,40\}$. The stationary noise model was
\[
 X_t=\frac{\varepsilon_t+\theta\varepsilon_{t-1}}{\sqrt{1+\theta^2}},
 \qquad \theta\in\{0,0.6\},
\]
with independent coordinates and iid innovations over time. Innovations were either symmetric Rademacher or Student $t_5$ scaled by $\sqrt{3/5}$ to variance one. Gaussian calibration replaced these innovations by iid standard Gaussians, preserving all lag covariances exactly. The stationary MA(1) construction uses one additional innovation and requires no burn-in.

Each of the four $(p,\theta)$ combinations used $10{,}000$ independent Gaussian trajectories to estimate its $0.95$ critical value. For each innovation law, $2{,}000$ additional independent trajectories evaluated size and power. Alternatives had one change at $\tau=240$ with dense jump vector $d=a\boldsymbol1_p/\sqrt p$ and $a\in\{0.5,1,1.5\}$. The same noise trajectory was reused across jump strengths to reduce simulation cost; it was never reused in calibration. The delivered script uses NumPy's default random generator with seed $20261102$ and records the complete numerical output.

\begin{table}[htbp]
\centering\small
\caption{Oracle Gaussian calibration: rejection proportions. Brackets give a 95\% Wilson interval for the null rejection proportion, conditional on the simulated critical value.}
\label{tab:sim}
\begin{tabular}{rrlrrrr}
\toprule
$p$&$\theta$&Innovation&Size [interval]&$a=0.5$&$a=1$&$a=1.5$\\
\midrule
10 & 0.0 & Rademacher & 0.052 [0.044, 0.063] & 0.409 & 0.997 & 1.000 \\
10 & 0.0 & t5 & 0.056 [0.046, 0.066] & 0.414 & 0.997 & 1.000 \\
10 & 0.6 & Rademacher & 0.052 [0.044, 0.063] & 0.181 & 0.870 & 1.000 \\
10 & 0.6 & t5 & 0.049 [0.040, 0.059] & 0.186 & 0.877 & 1.000 \\
40 & 0.0 & Rademacher & 0.038 [0.030, 0.047] & 0.159 & 0.908 & 1.000 \\
40 & 0.0 & t5 & 0.051 [0.042, 0.061] & 0.176 & 0.923 & 1.000 \\
40 & 0.6 & Rademacher & 0.049 [0.040, 0.059] & 0.102 & 0.539 & 0.976 \\
40 & 0.6 & t5 & 0.051 [0.042, 0.062] & 0.105 & 0.524 & 0.978 \\
\bottomrule
\end{tabular}
\end{table}

The null rejection proportions ranged from $0.038$ to $0.0555$. The independent Rademacher case with $p=40$ was conservative relative to $0.05$, even allowing for its reported conditional simulation interval. All other displayed size intervals contained $0.05$. Positive temporal dependence reduced power at a fixed jump norm, consistent with an increased window-noise variance. These experiments are illustrations of the Gaussian approximation; they do not establish the asymptotic bounds or compare optimality against competing methods.

For $a=1$, median absolute location errors ranged from 3 to 12 observations. The confidence set in Theorem~\ref{thm:single} covered the true location in every replicate, but its median interval width was 287 observations in every configuration, equal to the width of the entire admissible range $\{97,\ldots,384\}$. Thus these globally calibrated sets were usually uninformative in this experiment. This is direct evidence of their conservatism, not evidence of efficient uncertainty quantification. The experiment evaluates oracle covariance calibration only; it does not evaluate the estimated-covariance procedure or multiple-change recovery.

At a rejection probability near $0.05$, the conditional Monte Carlo standard error from $2{,}000$ trials is about $0.0049$, and it is at most $0.0112$ for any rejection probability. The Wilson intervals omit uncertainty from estimating the Gaussian critical value using $10{,}000$ simulations. The finite-simulation term in Section~\ref{sec:feasible} describes how that additional error can enter a theoretical calibration bound. No empirical dataset is analyzed.

\subsection{Strong-factor calibration stress test}
We next examine the distributional distinction between retaining Gaussian quadratic structure and replacing squared Gaussian scores by a scalar Gaussian process. Let
\[
 X_t=a\boldsymbol1_p f_t+e_t,\qquad a\in\{0,0.5,1\},
\]
where the scalar factor and each idiosyncratic coordinate are independent normalized MA(1) processes with coefficient $\theta=0.6$. Their innovations are either all Rademacher or all variance-one Student $t_5$. We use $n=480$, $m=96$, and $p\in\{40,600\}$, so the latter configuration has $p>n$. The instantaneous spatial covariance $B_p=I_p+a^2\boldsymbol1_p\boldsymbol1_p^\top$ is full rank for every loading.

Write $C=(c_{ij})$ for the exact temporal covariance of scalar normalized MOSUM windows. Its diagonal is $v_m=1+2\theta(1-3/(2m))/(1+\theta^2)$. Gaussian window vectors have cross-covariance $c_{ij}B_p$, and their squared norms $Q_i$ therefore satisfy
\[
 \E Q_i=v_m\tr B_p,\qquad
 \Cov(Q_i,Q_j)=2c_{ij}^2\tr(B_p^2).
\]
The first calibration simulates the Gaussian window vectors and uses the maximum of their actual squared norms. The diagnostic scalar surrogate replaces $(Q_i)_i$ by a Gaussian vector with exactly the displayed mean and covariance. Equivalently, its coordinates are
\[
 \widetilde Q_i=v_m\tr B_p+v_m\sqrt{2\tr(B_p^2)}\,U_i,
 \qquad \Cov(U_i,U_j)=c_{ij}^2/v_m^2.
\]
This surrogate deliberately isolates the extra scalar-Gaussian approximation step. It is not an implementation of Li et al.~\cite{lcww2024}, and this experiment is not a performance comparison with their procedure under its assumptions.

Each calibration uses $5{,}000$ Gaussian draws; $1{,}000$ independent non-Gaussian trajectories per innovation law and dimension estimate null rejection probabilities at nominal level $0.05$. Trajectories are reused across factor loadings within a configuration, and the standardized scalar-surrogate calibration is shared because its correlation matrix does not depend on $p$ or $a$. Calibration and evaluation trajectories are independent. The script \texttt{mosum\_factor\_simulation.py} uses seed $20261103$ and saves the cutoffs, rejection proportions, and conditional Wilson intervals in \texttt{mosum\_factor\_results.csv}.

\begin{table}[htbp]
\centering\small
\caption{Oracle calibration under a full-rank factor model. Entries are null rejection proportions with conditional 95\% Wilson intervals. The scalar surrogate is a diagnostic Gaussian replacement of squared scores, not an implementation of a competing MOSUM procedure.}
\label{tab:factor-stress}
\begin{tabular}{rrlcc}
\toprule
$p$ & $a$ & Innovations & Quadratic calibration & Scalar surrogate\\
\midrule
40 & 0.0 & Rademacher & 0.051 [0.039, 0.066] & 0.132 [0.112, 0.154] \\
40 & 0.5 & Rademacher & 0.051 [0.039, 0.066] & 0.304 [0.276, 0.333] \\
40 & 1.0 & Rademacher & 0.052 [0.040, 0.068] & 0.347 [0.318, 0.377] \\
40 & 0.0 & $t_5$ & 0.041 [0.030, 0.055] & 0.154 [0.133, 0.178] \\
40 & 0.5 & $t_5$ & 0.038 [0.028, 0.052] & 0.285 [0.258, 0.314] \\
40 & 1.0 & $t_5$ & 0.036 [0.026, 0.049] & 0.341 [0.312, 0.371] \\
600 & 0.0 & Rademacher & 0.053 [0.041, 0.069] & 0.076 [0.061, 0.094] \\
600 & 0.5 & Rademacher & 0.052 [0.040, 0.068] & 0.347 [0.318, 0.377] \\
600 & 1.0 & Rademacher & 0.048 [0.036, 0.063] & 0.348 [0.319, 0.378] \\
600 & 0.0 & $t_5$ & 0.062 [0.049, 0.079] & 0.080 [0.065, 0.098] \\
600 & 0.5 & $t_5$ & 0.060 [0.047, 0.076] & 0.362 [0.333, 0.392] \\
600 & 1.0 & $t_5$ & 0.058 [0.045, 0.074] & 0.368 [0.339, 0.398] \\
\bottomrule
\end{tabular}
\end{table}

Quadratic-calibrated rejection proportions range from $0.036$ to $0.062$. Eleven of the twelve conditional Wilson intervals contain $0.05$; the $p=40$, $a=1$, Student-$t_5$ configuration is modestly conservative, with interval $[0.026,0.049]$. The scalar surrogate rejects between $0.076$ and $0.368$, and its distortion grows with the factor loading. At $p=600$, increasing the loading from zero to one changes scalar-surrogate rejection from $0.076$ to $0.348$ for Rademacher innovations and from $0.080$ to $0.368$ for Student innovations. Thus increasing the ambient dimension does not itself restore a scalar Gaussian approximation when a common factor dominates the quadratic variation.

These experiments support the practical relevance of preserving quadratic shape in a strong-factor model, including $p>n$. They do not demonstrate sharp dimensional rates, estimated-covariance validity, or useful confidence-set lengths. The Wilson intervals condition on simulated cutoffs and omit their Monte Carlo uncertainty; at probability $0.05$, evaluation standard error is about $0.0069$. Both the original numerical study and this stress test use oracle covariance. A comparison using estimated covariance, multiple changes, local confidence intervals, and competing procedures remains necessary to establish a complete methodological advantage.

\section{Scope, statistical significance, and research priorities}\label{sec:discussion}
\paragraph{What the approximation establishes.}
Theorem~\ref{thm:main} gives a finite-moment sufficient-condition bound for Euclidean MOSUM maxima with scale-dependent control of temporal and cross-sectional dependence. Exact covariance matching alone is not a novelty claim: it already appears in general Gaussian approximation theory. The most useful distinction is the retention of quadratic structure under covariance geometries where scalar Gaussianization is inappropriate. Theorem~\ref{thm:factor-example} makes that distinction concrete with full-rank common-factor noise, and Section~\ref{sec:comparison} identifies a specific obstruction to directly applying a sparsely convex-set nondegeneracy condition. Neither argument establishes that every competing method fails or that the present rates are optimal.

\paragraph{Dimension, window size, and the number of changes.}
In the roughly isotropic regime, the geometric-decay bound requires
\[
 m\gg p\,n^{2/3}(\log n)^{17/3},
 \qquad\text{and, for }m\asymp n,\quad p^3(\log n)^{17}=o(n).
\]
These conditions are restrictive and do not justify arbitrary high ambient dimension with an isotropic covariance. Corollary~\ref{cor:effective-rank} explains the different favorable regime: replace ambient dimension by $r_{2,m}$ only when the dependence inflation $a_m$ and moment ratio $\kappa$ are controlled. Even then, the present proof requires comparatively long windows. Combined with spacing at least $3m$, windows of order $n$ allow only a bounded number of separated changes. Improving the factor involving $n/m$ is therefore central to a useful short-window or multiscale theory. Simply maximizing over more bandwidths would require a joint approximation and would not remove the smallest-window bottleneck. Polynomial decay here also means sufficiently fast decay of summable dependence tails; it is not a general long-memory result.

\paragraph{Power and informative uncertainty.}
Corollary~\ref{cor:critical-spectral} improves the Gaussian envelope by separating trace from spectral norm. It does not remove the baseline noise norm from the triangle-inequality power argument. Proposition~\ref{prop:known-window-power} shows the gap in a deliberately simpler Gaussian benchmark. A sharper scanned analysis should control the centered quadratic and signal--noise cross terms separately, and a local analysis should study increments of squared contrasts near a change. The confidence sets in Theorems~\ref{thm:single}--\ref{thm:multi} are valid on a simultaneous noise event but may be uninformative. In the original numerical illustration, their median width equals the complete admissible search range despite substantially smaller estimation errors. Developing short confidence sets with justified coverage is an open improvement to this construction, not a consequence of the observed point-estimation accuracy.

\paragraph{Feasible calibration under alternatives.}
Theorem~\ref{thm:cov} controls covariance estimation from stationary noise; Theorem~\ref{thm:residual} adds a proved, deterministic residual-contamination bound. The latter reduces inference under changes to a verifiable preliminary-fit condition, but does not establish that condition for the suppression procedure. A complete feasible method needs an explicit segmentation or mean-estimation algorithm, a bound on its integrated mean error, and a joint choice of covariance bandwidth and scanning window. The fourth-moment and covariance-estimation requirements can be more restrictive than the third-moment oracle approximation. A comparison theorem based directly on errors of the filtered window covariances, instead of full-array operator norm, may preserve more of the effective-rank advantage; such a theorem remains to be proved.

\paragraph{Empirical and computational significance.}
The factor stress test examines the proposed distributional distinction, including an example with $p>n$. Its scalar surrogate is a diagnostic comparator, not an implementation of the complete procedure of Li et al.~\cite{lcww2024}. All reported experiments use oracle covariance and do not validate residual calibration, multiple-change uncertainty, or optimal rates. A methodological study should next implement covariance estimation, compare against the closest applicable MOSUM and panel procedures at controlled size, and report power, change-count accuracy, localization error, simultaneous coverage, interval length, and runtime. Strong factors, nonlinear temporal dependence, unequal spacing, and sensitivity to bandwidth choice should be included. A scalable Gaussian simulation scheme also requires an implementation and complexity analysis; structured covariance alone does not supply either.

\paragraph{Mathematical status and priorities.}
The effective-rank corollary is an interpretation of the existing approximation bound. The factor-model, residual-contamination, and known-window benchmark statements are proved additions, with their distinct domains stated explicitly. The main anti-concentration step remains the supplied unpublished result~\cite{shevtsov}; its validity and availability are necessary for independent verification of the approximation theorem. A broader priority claim requires further theorem-level comparison with the convex-set literature, including recent work~\cite{ChangChenWu2024,FangKoike2024,LiuYangZhou2025}. The most valuable next advances are a better short-window bound, a complete residual-calibration guarantee under changes, and local confidence procedures whose lengths improve on the global-envelope construction. The present paper provides a transparent sufficient-condition foundation and a concrete covariance regime of interest, without asserting that these remaining advances have been achieved.

\appendix
\section{Proof ingredients}
\subsection{Functional dependence and finite-memory approximation}
Let $\mathcal F_s=\sigma(\varepsilon_j:j\le s)$ and
$P_sU=\E(U\mid\mathcal F_s)-\E(U\mid\mathcal F_{s-1})$.
Coupling the innovation at time $s$ gives
\[
 \norm{P_sX_t}_{2,2}\le\delta_2(t-s),\qquad s\le t.
\]
The remote-past tail is trivial, so the martingale expansion is valid in $L^2$.
For arbitrary finitely supported deterministic scalar weights $(a_t)$, Hilbert-space orthogonality and the triangle inequality give
\begin{align}\label{eq:variance}
 \E\norm{\sum_t a_tX_t}_2^2
 &=\sum_s\norm{\sum_t a_t P_sX_t}_{2,2}^2\notag\\
 &\le\sum_s\left(\sum_{t\ge s}|a_t|\delta_2(t-s)\right)^2
 \le D^2\sum_t a_t^2.
\end{align}
The last step is the discrete convolution inequality $\norm{a*d}_{\ell^2}\le\norm a_{\ell^2}\norm d_{\ell^1}$, which also follows by Minkowski's inequality. Since the normalized window weights have sum of squares one,
\begin{equation}\label{eq:trace}
 \tr V_m\le D^2,\qquad \nu_m\le\sqrt2 D^2,\qquad \chi\ge1/\sqrt2.
\end{equation}

Define
\[
 X_t^{(\ell)}=\E(X_t\mid\varepsilon_t,\ldots,\varepsilon_{t-\ell+1}).
\]
This process is $(\ell-1)$-dependent. Successively revealing older innovations gives a reverse-order martingale expansion. Its $k$th difference has $L^q(\ell^2)$ norm at most $\delta_q(k)$: replace that innovation by an independent copy and use conditional Jensen. Martingale convergence and summability therefore imply
\begin{equation}\label{eq:memory}
 \norm{X_t-X_t^{(\ell)}}_{q,2}\le\Theta_q(\ell),\qquad
 \norm{X_t^{(\ell)}}_{3,2}\le K.
\end{equation}
Write $S_i^{(\ell)},T_\ell$ for the associated windows and maximum. The triangle inequality implies
\[
 \norm{S_i^X-S_i^{(\ell)}}_{q,2}\le\sqrt{2m}\,\Theta_q(\ell).
\]
A union bound and Markov's inequality give, with
\begin{equation}\label{eq:ax}
 a_x=\sqrt{2m}\,\Theta_q(\ell)(N/r)^{1/q},
 \qquad \Pp(|T_X-T_\ell|>a_x)\le r.
\end{equation}
If the tail is zero the difference is identically zero.

\subsection{A smooth comparison lemma for local dependence}
\begin{lemma}[Dependency graph comparison]\label{lem:graph}
Let $Y_1,\ldots,Y_n$ be centered random vectors in any finite-dimensional normed space $(E,\norm\cdot_*)$. Suppose they have a dependency graph with closed neighborhoods $A_t$, $\max_t|A_t|\le d_0$, and $\norm{\norm{Y_t}_*}_{L^3}\le B$. Let $W=\sum_tY_t$ and let $H$ be centered Gaussian with covariance $\Cov(W)$. If $f$ is bounded and $C^3$ with bounded derivatives, then
\[
 |\E f(W)-\E f(H)|\le C n d_0^2 B^3\,
 \sup_x\sup_{\norm{u_j}_*\le1}|D^3f(x)[u_1,u_2,u_3]|.
\]
Here a dependency graph means that two disjoint sets of variables are independent whenever there is no graph edge joining their vertex sets. The constant is absolute, independent of dimension and the chosen norm. The Gaussian covariance may be singular.
\end{lemma}
\begin{proof}
Put $\Sigma=\Cov(W)$ and let $g$ be the Gaussian Ornstein--Uhlenbeck solution to
\[
 \tr(\Sigma D^2g(x))-Dg(x)[x]=f(x)-\E f(H).
\]
One representation is $g(x)=-\int_0^\infty\{\E f(e^{-t}x+\sqrt{1-e^{-2t}}H)-\E f(H)\}\,dt$.
Differentiating three times gives $\norm{D^3g}_*\le\norm{D^3f}_*/3$.
This representation uses no inverse covariance; it remains valid for singular $\Sigma$.

Let $U_t=\sum_{j\in A_t}Y_j$ and $W_t=W-U_t$. Independence and centering yield $\E Dg(W_t)[Y_t]=0$. Taylor expansion therefore gives
\[
 \E Dg(W)[Y_t]=\sum_{j\in A_t}\E D^2g(W_t)[Y_t,Y_j]+R_t,
 \quad |R_t|\le\tfrac12\norm{D^3g}_*\E\{\norm{Y_t}_*\norm{U_t}_*^2\}.
\]
For $j\in A_t$ let $W_{tj}=W-\sum_{k\in A_t\cup A_j}Y_k$. The pair $(Y_t,Y_j)$ is independent of $W_{tj}$. Replace $D^2g(W_t)$ by $D^2g(W_{tj})$, factor the pair covariance, and then replace $\E D^2g(W_{tj})$ by $\E D^2g(W)$. Each replacement is bounded by $\norm{D^3g}_*$ times a sum of triple products of norms, or a product of a second moment and a first moment. H\"older's inequality bounds each such product by $B^3$. There are at most $C d_0^2$ terms for each $t$.

Finally, non-neighboring variables have zero covariance, so
\[
 \Sigma=\sum_t\sum_{j\in A_t}\E(Y_tY_j^\top).
\]
The factored terms cancel $\E\tr(\Sigma D^2g(W))$ in the Stein identity. Summing the remainders proves the claim. All tensor contractions above are bounded by the stated multilinear norm; no Euclidean dimension factor is introduced.
\end{proof}

Apply this lemma on $E=(\R^p)^N$ with
\[
 \norm{x}_*=\max_{i\in I}\norm{x_i}_2,\qquad
 Y_t=(a_{it}X_t^{(\ell)})_{i\in I},
\]
where $a_{it}\in\{0,\pm(2m)^{-1/2}\}$ are the window weights. Their graph joins time indices at distance less than $\ell$; hence $d_0\le2\ell$ and $B\le K/\sqrt{2m}$. Let $H_\ell$ be Gaussian with the exact covariance of $(S_i^{(\ell)})_{i\in I}$ and put $T_{G,\ell}=\norm{H_\ell}_*$. Then
\begin{equation}\label{eq:smooth}
 |\E f((S_i^{(\ell)})_i)-\E f(H_\ell)|
 \le C\frac{n\ell^2 K^3}{m^{3/2}}\norm{D^3f}_*.
\end{equation}

\subsection{Smooth approximation of the maximum of norms}
Let $L=\log(2N)$, fix $\epsilon>0$, and set
\[
 r_i(x)=\sqrt{\norm{x_i}_2^2+\epsilon^2},\qquad
 F(x)=\beta^{-1}\log\sum_i e^{\beta r_i(x)},\qquad \beta=L/\epsilon.
\]
Then $\norm{x}_*\le F(x)\le\norm{x}_*+2\epsilon$.
Choose a fixed nonincreasing $C^\infty$ function $h$ equal to one on $(-\infty,0]$ and zero on $[1,\infty)$. For $z\in\R$ put
\[
 f_z(x)=h\left(\frac{F(x)-z-2\epsilon}{\epsilon}\right).
\]
It satisfies
\begin{equation}\label{eq:sandwich}
 \boldsymbol1\{\norm{x}_*\le z\}\le f_z(x)
 \le\boldsymbol1\{\norm{x}_*\le z+3\epsilon\}.
\end{equation}
The regularized norm has first, second, and third derivative norms at most $1,C/\epsilon,C/\epsilon^2$. Differentiating the soft maximum expresses its second derivative as a weighted Hessian plus $\beta$ times a covariance of first derivatives; its third derivative consists of weighted third derivatives, three covariance terms with coefficient $\beta$, and a third centered moment with coefficient $\beta^2$. All weights are nonnegative and sum to one. Thus
\[
 \norm{DF}_*\le1,\quad \norm{D^2F}_*\le C L/\epsilon,
 \quad\norm{D^3F}_*\le C L^2/\epsilon^2.
\]
The chain rule yields $\norm{D^3f_z}_*\le C L^2/\epsilon^3$, uniformly in $z$. Combining \eqref{eq:smooth}--\eqref{eq:sandwich}, with
\begin{equation}\label{eq:B}
 B_\epsilon=C\frac{n\ell^2K^3L^2}{m^{3/2}\epsilon^3},
\end{equation}
gives both inequalities
\begin{align}\label{eq:cdf-smooth}
 \Pp(T_\ell\le z)&\le\Pp(T_{G,\ell}\le z+3\epsilon)+B_\epsilon,\notag\\
 \Pp(T_{G,\ell}\le z)&\le\Pp(T_\ell\le z+3\epsilon)+B_\epsilon.
\end{align}

\subsection{Coupling the Gaussian covariances exactly}
Construct a jointly Gaussian pair $(H,H_\ell)$ whose joint covariance is that of $((S_i^X)_i,(S_i^{(\ell)})_i)$. Its first marginal has exactly the law of $(S_i^Z)_i$; the second is the comparator in \eqref{eq:smooth}. By \eqref{eq:memory},
\[
 \E\norm{H_i-H_{\ell,i}}_2^2\le2m\Theta_2(\ell)^2.
\]
For any centered Gaussian vector $U$ with $\E\norm U_2^2\le v^2$, Gaussian Lipschitz concentration gives
\begin{equation}\label{eq:gauss-tail}
 \Pp\{\norm U_2>v(1+\sqrt{2x})\}\le e^{-x},\qquad x>0.
\end{equation}
Indeed $\E\norm U\le v$, and the norm of a covariance square root as a linear operator is at most $v$. A union bound therefore gives
\[
 \Pp\{|T_Z-T_{G,\ell}|>a_g\}\le r,
 \quad a_g=\sqrt{2m}\Theta_2(\ell)(1+\sqrt{2\log(N/r)}).
\]
Since $\Theta_2\le\Theta_q$ and $1+\sqrt{2\log t}\le C_q t^{1/q}$ for $t\ge2$,
\begin{equation}\label{eq:a}
 a_x+a_g\le C_q\sqrt m\Theta_q(\ell)(N/r)^{1/q}=:a.
\end{equation}
No long-run covariance substitution is used.

\subsection{External quadratic anti-concentration input and its application}
The inequality below is the specific external input used by the approximation proof. It is taken from the supplied unpublished manuscript~\cite{shevtsov}; the present paper verifies its Gaussian-window representation and consequences, but does not reproduce a proof of that input.
Factor the full covariance of $H$ and write $H_i=L_iG$ for one standard Gaussian vector $G$. Then
\[
 T_Z^2=\max_i G^\top A_iG,\qquad A_i=L_i^\top L_i\succeq0,
\]
and
\[
 \tr A_i=\tr V_m,\qquad 2\tr(A_i^2)=2\tr(V_m^2)=\nu_m^2.
\]
The supplied theorem, applied to $A_i/\nu_m$ with shifts $\tr A_i/\nu_m$, gives
\begin{equation}\label{eq:AC-square}
 \sup_z\Pp(z<T_Z^2\le z+u)
 \le C_S\sqrt{\frac{uL}{\nu_m}}\wedge1,
 \qquad C_S=2(2+\sqrt2).
\end{equation}
The number of forms in this application is $N$, the number of windows, not the vector dimension $p$.

By \eqref{eq:trace} and \eqref{eq:gauss-tail},
\[
 \Pp(T_Z>R)\le r,\qquad R=D(1+\sqrt{2\log(N/r)})\le C D\sqrt\Lambda.
\]
For $h_0>0$ and $0\le z\le R$, the interval $(z,z+h_0]$ becomes an interval of length at most $h_0(2R+h_0)$ after squaring. Negative $z$ are handled by nonnegativity, using width at most $h_0^2$ when the interval crosses zero. For $z>R$ use the tail bound. Consequently
\begin{equation}\label{eq:AC-norm}
 \sup_z\Pp(z<T_Z\le z+h_0)
 \le r+C_S\sqrt{\frac{h_0(2R+h_0)L}{\nu_m}}.
\end{equation}
All $H_i$ have nonzero covariance under $\nu_m>0$, so $T_Z$ has no atoms; endpoint choices do not affect these estimates.

\section{Completion of the main proof}
Combining the two perturbation bounds with \eqref{eq:cdf-smooth}, in each direction, gives
\[
 \Pp(T_Z\le z-h_0)-B_\epsilon-2r
 \le\Pp(T_X\le z)
 \le\Pp(T_Z\le z+h_0)+B_\epsilon+2r,
\]
where $h_0=3\epsilon+a$. Applying \eqref{eq:AC-norm} proves the useful unoptimized inequality
\begin{equation}\label{eq:unoptimized}
 \rho_{n,m}\le\min\left\{1,3r+
 C\frac{n\ell^2K^3L^2}{m^{3/2}\epsilon^3}
 +C\sqrt{\frac{(3\epsilon+a)(2R+3\epsilon+a)L}{\nu_m}}\right\}.
\end{equation}
This holds for every $\epsilon>0$, with $a$ and $R$ defined above, and can be optimized numerically if desired.

For the stated simplified rate, put
\[
 A=\frac{n\ell^2\kappa^3\Lambda^2}{m^{3/2}},\quad
 H=\chi\Lambda^{3/2},\quad
 t=\sqrt m\frac{\Theta_q(\ell)}D(N/r)^{1/q},\quad
 d=\epsilon/D.
\]
When $d+t\le1$, \eqref{eq:unoptimized}, $\Lambda>1$, and $R\le CD\sqrt\Lambda$ imply
\[
 \rho_{n,m}\le C_q\{r+A d^{-3}+\sqrt{H(d+t)}\}.
\]
Take $d=A^{2/7}H^{-1/7}$. The two $d$-dependent terms have common order
\[
 A^{1/7}H^{3/7}
 =\left\{\frac{n\ell^2\kappa^3\chi^3\Lambda^{13/2}}{m^{3/2}}\right\}^{1/7},
\]
and $\sqrt{Ht}$ is the last term in \eqref{eq:main}. This proves the bound in the nontrivial case: if the sum of the two proposed errors is sufficiently small, then $H\ge c>0$ by \eqref{eq:trace}, $\sqrt{Hd}$ and $\sqrt{Ht}$ are small, and therefore $d+t\le1$. In all remaining cases the trivial bound $\rho_{n,m}\le1$ proves \eqref{eq:main} after increasing $C_q$. This establishes Theorem~\ref{thm:main}.

\end{document}